\documentclass[11pt]{article}

\usepackage[T1]{fontenc}
\usepackage{lmodern}
\usepackage{xcolor}
\usepackage{amssymb}
\usepackage{makecell}
\usepackage{geometry}
\usepackage{amsmath,amssymb,amsthm}
\usepackage{microtype}
\usepackage[hidelinks]{hyperref}
\usepackage{marginnote}
\usepackage[
  size=footnotesize,     
  linecolor=orange,
  backgroundcolor=orange!25,
  bordercolor=orange,
  textwidth=\marginparwidth 
]{todonotes}

\usepackage{stmaryrd}
\usepackage{mathrsfs}

\newtheorem{theorem}{Theorem}
\newtheorem*{theorem*}{Theorem}
\newtheorem{lemma}[theorem]{Lemma}
\newtheorem{proposition}[theorem]{Proposition}
\newtheorem{corollary}[theorem]{Corollary}
\newtheorem*{corollary*}{Corollary}
\theoremstyle{definition}
\newtheorem{definition}[theorem]{Definition}
\theoremstyle{remark}
\newtheorem{rmk}{Remark}

\newcommand{\C}{\mathbb C}
\newcommand{\Q}{\mathbb Q}
\newcommand{\N}{\mathbb N}
\newcommand{\R}{\mathbb R}

\newcommand{\E}{\mathcal E}
\newcommand{\trdeg}{\operatorname{trdeg}}
\newcommand{\rk}{\operatorname{rank}}

\title{Arithmetical completeness of an equational calculus for multiplication and shifted exponentiation}

\author{%
  \begin{tabular}[t]{@{}c@{}}
    Velibor Bojkovi\'c \\
    MBZUAI \\
    Abu Dhabi, United Arab Emirates \\
    \texttt{velibor.bojkovic@mbzuai.ac.ae}
  \end{tabular}%
  \quad\quad
  \begin{tabular}[t]{@{}c@{}}
    Mladen Zeki\'c \\
    Union University, School of Computing \\
    Kneza Mihaila 6, Belgrade, Serbia \\
    \texttt{mzekic@raf.rs}
  \end{tabular}%
}

\date{}
\begin{document}
\maketitle
\begin{center} \emph{\small In memory of Kosta Do\v sen} \end{center}

\begin{abstract}
We prove that the equational calculus consisting of the commutative monoid axioms together with two standard exponentiation axioms is complete with respect to the positive integers with multiplication and shifted exponentiation $(1+x)^y-1$. This answers a question of Do\v{s}en and Petri\'{c}, extending their completeness theorem for formulae in which each letter occurs at most once. After reducing formulae to normal form, we use Ax's functional
transcendence theorem to show that prime formulae which are distinct modulo the commutative monoid axioms have algebraically independent analytic interpretations over $\mathbb C$. Wilkie's o-minimality theorem then allows us to pass from identities on positive integer tuples to identities throughout the positive real domain.
\end{abstract}

\begin{quotation}


\end{quotation}
\section{Introduction}

Completeness -- the correspondence between truth and provability -- is among the most fundamental notions in logic and the foundations of mathematics. It was central to Hilbert's program, whose aim was to capture all of mathematical truth within a single formal system. G\"{o}del's incompleteness theorems showed that this ideal is unattainable for formal systems rich enough to express arithmetic, but completeness can fail even in far simpler settings, such as equational calculi.

A classic example is Tarski's high school algebra problem, which asks whether all identities valid over the positive integers in the language of addition, multiplication and exponentiation can be proved using the axioms given by the elementary algebraic identities usually taught in high school. This problem was answered negatively by Wilkie~\cite{W80, W00}, who found an identity valid over the positive integers that cannot be proved using those axioms, thereby showing that the corresponding equational calculus is not complete. 

Although classically, the axioms in Tarski's high school problem were naturally interpreted over natural numbers, the choice of an interpretation may also be guided by a mathematical problem outside arithmetic. This is particularly prominent in category theory, where for example, isomorphisms of objects give rise to equational calculi whose laws may resemble familiar arithmetic identities. In this paper, we consider one such equational calculus, which can be seen as a restriction of system from Tarski's high school algebra problem. More precisely, our system $\mathbf S$ consists of the commutative monoid axioms with respect to ``multiplication'' and ``exponentiation'' axioms (see Section \ref{Section:SystemS} for a detailed description of $\mathbf{S}$):
$$
\E(x,1)=x, \qquad \E(\E(x,y),z)=\E(x,y\cdot z).
$$
If we interpret $\E$ as the \emph{shifted exponentiation}, i.e. for positive integers $x$ and $y$, we put $\E(x,y)=(1+x)^y-1$, and denote the resulting model as $\mathcal N$, then the main result of the present paper is the following (see Theorem \ref{thm:main})

\begin{theorem*}
    The system $\mathbf S$ is complete with respect to the arithmetic model $\mathcal N$.
\end{theorem*}

As we mentioned above, the motivation for present work comes from category theory. Namely, the system $\mathbf{S}$ originates in Soloviev's characterization \cite{S93} of isomorphic objects in the free symmetric monoidal closed category (see also  \cite{S83}). Soloviev's proof in \cite{S93} relies on techniques from the lambda calculus as it makes use of a sequent calculus for the multiplicative fragment of intuitionistic linear logic with unit, in which derivations are annotated with lambda terms.

A new and self-contained proof of Soloviev's result was given by Do\v sen and Petri\' c in \cite{DP97}. Their insight in \emph{loc. cit.} is to reduce the characterization of isomorphic objects in the free symmetric monoidal closed category to the characterization of isomorphic objects in the category of finite pointed sets, where isomorphism is determined by cardinality. In this way, they obtained an interpretation of isomorphisms in the free symmetric monoidal closed category in the arithmetic of natural numbers given by the aforementioned model $\mathcal N$. Their proof rests on the following result
\begin{theorem*}[Do\v sen-Petri\'c] The system $\mathbf S$ is complete with respect to the model $\mathcal N$ for diversified formulae, i.e. for formulae in which every propositional letter occurs at most once.
\end{theorem*}

The authors leave open the question whether every identity valid in model $\mathcal N$, without the diversifications restriction, is provable in $\mathbf S$. They further emphasize the importance of this problem in the context of \emph{relevant categories} in \cite{DP07} (see Section \ref{sec main cor})\footnote{The term \textit{relevant} reflects the connection between these categories and \textit{relevant logic}. In this context the diagonal natural transformation $X\to X\otimes X$ provides a categorical interpretation of contraction, while the types of arrows in the free relevant category correspond to sequents in the multiplicative conjunction-implication fragment of relevant logic with unit.}.

Our completeness theorem above implies Do\v sen-Petri\'c theorem. Moreover, in view of the aforementioned connection with relevant categories, it implies the following corollary (see Corollary \ref{main cor}). By abuse of notation, we denote by the same letters the objects of a category and their corresponding formulae in $\mathbf S$.

\begin{corollary*}
Let $\mathcal R$ be a relevant category freely generated by a set of propositional letters. For objects $A$ and $B$ in $\mathcal R$, the following holds
\[
\mathbf S\vdash A= B
\quad\Longleftrightarrow\quad
A\text{ and }B\text{ are isomorphic in }\mathcal R.
\]
\end{corollary*}

The structure of the paper is as follows. In the next section we introduce the relevant notions and preliminaries. The proof of the main result is presented in Section 3 and combines two main ingredients. After reducing formulae in $\mathbf S$ to their normal forms, we study their functional interpretations as functions over positive real numbers, and in particular as germs of complex analytic functions at a suitably chosen point. Using Ax's functional transcendence theorem, we prove that prime formulae which are pairwise distinct modulo the commutative-monoid axioms are algebraically independent over $\mathbb C$. Consequently, formulae whose normal forms are distinct modulo commutative-monoid axioms have \emph{distinct} functional interpretations. 

The second ingredient is Wilkie's o-minimality theorem, which we use to show that two functional interpretations agreeing on all positive integer tuples also agree on positive real numbers. Together with the separation of distinct normal forms, this implies that every identity valid in $\mathcal N$ is provable in $\mathbf S$. 

We conclude in Section 4 by discussing several different models of $\mathbf S$ on the positive integers. 

\medskip
\textbf{Acknowledgments:} We would like to thank Z.~Petri\'c for introducing us to the problem considered in this paper and for valuable discussions on the topic.
    
\section{Preliminaries}

\subsection{The problem setup} \label{Section:SystemS}

In this work we deal with a formal system $\mathbf S$ whose formulae are constructed from an infinite set \(\mathcal P \) of propositional letters and the constant $ I $, using two binary connectives $\cdot$ and $\E(\cdot,\cdot)$. This system is an equational calculus whose theorems are of the form $A= B$, where $A$ and $B$ are formulae while the axiom schemata and inference rules of $\mathbf{S}$ are given by:

\medskip
{\small 
\noindent
\begin{minipage}[t]{0.45\textwidth}
  \noindent\textit{Axiom schemata}
  \smallskip

  \begin{tabular}{@{}l@{\quad}l@{}}
  (M1) & $ I \cdot A= A$ \\
  (M2) & $(A\cdot B)\cdot C= A\cdot (B\cdot C)$ \\
  (M3) & $A\cdot B= B\cdot A$ \\
  (S1) & $\E(A,  I )= A$ \\
  (S2) & $\E(A, B\cdot C)= \E(\E(A, B), C)$
  \end{tabular}
\end{minipage}%
\hfill
\begin{minipage}[t]{0.52\textwidth}
  \noindent\textit{Inference rules}
  \smallskip

  \begin{tabular}{@{}l@{}}
  $A= A$ \\
  From $A= B$, infer $B= A$. \\
  From $A= B$ and $B= C$, infer $A= C$. \\
  From $A= B$ and $C= D$, infer $A\cdot C= B\cdot D$. \\
  From $A= B$ and $C= D$, infer $\E(A, C)= \E(B, D)$.
  \end{tabular}
\end{minipage}
}

\medskip 
If $A= B$ is a theorem of $\mathbf{S}$, we write $\mathbf{S}\vdash A= B$ and say that $A$ and $B$ are \textit{provably equal}. A \emph{model} of $\mathbf{S}$, written $\mathcal{M}\vDash \mathbf{S}$, is a structure $\mathcal{M} = (M, \cdot_{\mathcal{M}}, \E_{\mathcal{M}},  I _{\mathcal{M}})$, where $M$ is a non-empty set equipped with concrete operations corresponding to the connectives $\cdot$ and $\E(\cdot,\cdot)$, and a distinguished element representing $ I $, such that under every letter assignment (or valuation) $v \colon \mathcal P  \to M$, all axiom schemata are valid in $\mathcal{M}$ (where $=$ is interpreted as equality on $M$). If in addition every theorem of $\mathbf{S}$ is valid in $\mathcal{M}$, we say that $\mathbf{S}$ is \emph{sound} with respect to $\mathcal M$. Note that, in our setting, $\mathbf{S}$ is sound with respect to every model, since equality preserves all the inference rules. We say that $\mathbf{S}$ is \textit{complete} with respect to a model $\mathcal M$ if whenever $v(A) = v(B)$ holds under all valuations $v$ in $\mathcal{M}$, the equality $A = B$ is provable in $\mathbf{S}$.

In this paper, we focus on the concrete arithmetic model over the positive natural numbers $\mathbb{N}$, given by the structure $\mathcal N = (\mathbb{N}, \cdot, \E, 1)$. Here, multiplication $\cdot$ and the constant $1$ carry their standard arithmetic meanings, while  $\E \colon \mathbb{N} \times \mathbb{N} \to \mathbb{N}$ is defined via \textit{shifted exponentiation} $\E(x,y)=(1+x)^y-1$.  The connective $\E$ from $\mathbf{S}$ is interpreted by the operation $\E$, so that under any valuation $v \colon \mathcal P  \to \mathbb{N}$, 
\[
v(\E(A,B)) = \E\big(v(A), v(B)\big).
\]

System $\mathbf{S}$ is sound with respect to $\mathcal N$, which can be seen straightforwardly by induction on the length of a proof of $A= B$ in $\mathbf{S}$. The main objective of this paper is to establish the converse, i.e., the completeness part.

\begin{theorem}\label{thm:main}
The system $\mathbf{S}$ is complete with respect to the model $\mathcal N$.
\end{theorem}   

\subsection{Normalization}\label{sec:normalization}

Given finitely many formulae $B_1,\ldots,B_n$, a \emph{product}
of these formulae is any parenthesization of
\[
B_1\cdot\cdots\cdot B_n.
\]

We allow the empty product, which denotes $ I $,
and a product with a single factor denotes that factor itself.
By the commutative-monoid axioms, changing the order or the
parenthesization of the factors gives a provably equal
formula.

\begin{definition}\label{def:prime-normalized}
We define the class of \emph{prime formulae} inductively
as follows:
\begin{enumerate}
    \item Every propositional letter is prime.
    \item If $B$ and $C$ are finite products of prime formulae, with $C\neq  I $ and $B$ not of the form $\E(D,F)$, then $\E(B,C)$ is prime.
\end{enumerate}
A prime formula of the form $\E(B,C)$ is called a
\emph{power prime}. A formula is \emph{normalized}, or \emph{in normal form}, if it is a finite product of prime formulae.
\end{definition}

For example, if $p,q,r,s$ are propositional letters, the formulae $\E( I ,p)$ and $\E(p\cdot \E(q,r),s)$ are prime, while $\E(p, I )$ and $\E( I \cdot \E(p,q),r)$ are not. 

The definition is inductive in the sense that only formulae obtained by
finitely many applications of these clauses are admitted.
In particular, $ I $ is normalized, being the empty
product, but it is not prime. Every prime formula is
normalized, being a product with one factor. Note 
that $\E( I , p)$ is a power prime for every propositional
letter $p$. 

To compare normal forms, let $\equiv$ denote the
congruence on formulae generated by the three
commutative-monoid axiom schemata alone, without (S1)
and (S2). Thus $\equiv$ permits reordering and
reparenthesizing products and inserting or
deleting $ I $ as a factor. In particular,
\begin{equation}\label{eq cong equivalence}
A\equiv B
\quad\Longrightarrow\quad
\mathbf S\vdash A= B.
\end{equation}
We compare normal forms modulo $\equiv$.
Accordingly, when referring to distinct normal forms or
distinct prime formulae, we mean representatives of
distinct $\equiv$-classes.

\begin{lemma}\label{lem:normalization}
Every formula is provably equal in $\mathbf S$ to a
normalized formula.
\end{lemma}

\begin{proof}
We proceed by structural induction on the formula $A$.
If $A$ is a propositional letter or $ I $, then it
is already normalized.

Suppose first that $A=B\cdot C$. By the induction
hypothesis, there are normalized formulae $B_0$ and $C_0$
such that
\[
\mathbf S\vdash B= B_0,
\qquad
\mathbf S\vdash C= C_0.
\]
By congruence,
\[
\mathbf S\vdash B\cdot C= B_0\cdot C_0.
\]
Combining the prime factors of $B_0$ and $C_0$, and
removing any empty product using the unit axioms, gives
a normalized formula provably equal to
$B_0\cdot C_0$.

Now suppose that $A=\E(B,C)$. Again, the induction
hypothesis and congruence give normalized formulae
$B_0,C_0$ such that
\[
\mathbf S\vdash \E(B,C)= \E(B_0, C_0).
\]
If $C_0= I $, axiom (S1) gives 
\[
\mathbf S\vdash \E(B_0, C_0)= B_0, 
\] 
and $B_0$ is normalized.

Suppose, therefore, that $C_0\neq I $.
If $B_0$ is not of the form $\E(D,E)$, then $\E(B_0,C_0)$
is a power prime by Definition~\ref{def:prime-normalized}.

Otherwise, since $B_0$ is normalized and is of the form $\E(D,E)$, it is itself a power prime. By assumption, $D$ and $E$ are normalized,
$E\neq I $, and $D$ is not of the form $\E(F,G)$.
Using (S2) from right to left, we obtain
\[
\mathbf S\vdash \E(\E(D,E),C_0)=\E(D,E\cdot C_0)
\]
Both $E$ and $C_0$ are nonempty products of prime formulae, so their product is also a nonempty product of prime formulae. Since $D$ is not of the form $\E(F,G)$, the resulting formula is a power prime which completes the induction.
\end{proof}

\begin{rmk}\label{rem:normalization-contractions}
Apart from arranging products using the
commutative-monoid axioms, normalization consists of the
two contractions
\[
\E(A, I )\;\longmapsto\; A,\qquad \E(\E(A,B),C)\;\longmapsto\;\E(A,B\cdot C),
\]

applied after normalizing the subformulae.
These are precisely (S1) and (S2),  and each contraction strictly decreases the
number of occurrences of $\E$.

Thus the conditions defining a power prime exclude
exactly the two configurations eliminated by these
contractions. We note that Lemma~\ref{lem:normalization} establishes
the existence of a normal form, it does not establish
uniqueness modulo $\equiv$ (see~\cite[Section 6]{DP97}).
\end{rmk}
As a direct consequence of the previous lemma, we obtain the following corollary.
\begin{corollary}
Any two formulae $A, B$ with congruent normalizations are provably equal. 
\end{corollary}

\section{Formulae as functions}\label{sec:functional}

\subsection{Functional interpretation of formulae}

We next associate a function with each formula of
$\mathbf S$. We will use the same symbols for $\cdot$ and $\E$ whether considered in $\mathbf S$ or as functions, hoping that it will be clear from the context where they belong. 

We first notice that the shifted exponentiation extends to a function (denoted by the same letter) on positive real arguments
by setting
\[
\E(x,y)
:=
(1+x)^y-1
=
\exp\bigl(y\log(1+x)\bigr)-1,
\qquad x,y>0.
\]
Let us fix finitely many distinct propositional letters
$p_1,\ldots,p_n$, where $n\geq 1$.
For every formulae $A,B$ whose letters belong to this list, we
define
\[
F_A\colon (0,\infty)^n\longrightarrow(0,\infty)
\]
recursively by
\begin{align*}
F_{ I }(\mathbf x)
    &:=1,\\
F_{p_i}(\mathbf x)
    &:=x_i,\\
F_{A\cdot B}(\mathbf x)
    &:=F_A(\mathbf x)\cdot F_B(\mathbf x),\\
F_{\E(A,B)}(\mathbf x)
    &:=\E\bigl(F_A(\mathbf x),F_B(\mathbf x)\bigr)\\
    &\phantom{:}=
      \bigl(1+F_A(\mathbf x)\bigr)^{F_B(\mathbf x)}-1,
\end{align*}
where $\mathbf x=(x_1,\ldots,x_n)$.
We will fix the list of letters throughout the discussion,
so we suppress it from the notation in $F_A$.

\begin{rmk}\label{rmk domain of functions}
The domain of a functional interpretation depends on the
ambient list of propositional letters. For example, when
a formula consisting of a single letter $p$ is considered
on its own, its interpretation is the function
\[
F_p\colon (0,\infty)\longrightarrow(0,\infty),
\qquad F_p(x)=x.
\]
However, when considering a finite family of formulae,
we use a common domain $(0,\infty)^n$, with coordinates
corresponding to a fixed list $p_1,\ldots,p_n$ containing
all the letters occurring in that family. If $p=p_i$,
its interpretation on this common domain is the
coordinate projection
\[
F_p(x_1,\ldots,x_n)=x_i,
\]
which is independent of the remaining coordinates.

More generally, enlarging the ambient list merely adds
coordinates on which the interpretation of a given
formula does not depend, while reordering the list
permutes the coordinates. We use the same notation
$F_A$ for these interpretations, leaving the domain
and the correspondence between letters and coordinates
implicit whenever they are (hopefully) clear from the context.
\end{rmk}

\medskip

We note that the restriction of $F_A$ to $\mathbb N^n$ is exactly
the interpretation of $A$ in the arithmetic model
$\mathcal N$. Explicitly, if $v(p_i)=m_i\in\mathbb N$, then
\[
v(A)=F_A(m_1,\ldots,m_n).
\]

\begin{lemma}\label{lem:functional-soundness}
If $\mathbf S\vdash A= B$, then $F_A=F_B$ on
$(0,\infty)^n$.
\end{lemma}

\begin{proof}
Ordinary multiplication and the constant $1$ satisfy
the commutative-monoid axioms. Moreover, for positive
real numbers $x,y,z$,
\[
\E(x,1)=x
\]
and
\[
\begin{aligned}
\E(\E(x,y),z)
    &=\bigl(1+((1+x)^y-1)\bigr)^z-1\\
    &=(1+x)^{yz}-1\\
    &=\E(x,yz).
\end{aligned}
\]
These identities verify (S1) and (S2) under the
functional interpretation. Since all inference rules
preserve equality of functions, the conclusion follows
by induction on the derivation.
\end{proof}

In particular, $\equiv$-equivalent formulae have
the same functional interpretation. Thus the function
associated with a normal form does not depend on the
chosen representative of its $\equiv$-class (see \eqref{eq cong equivalence} and paragraph therein). 

If a normalized formula has prime factors
$Q_1,\ldots,Q_m$, then
\[
F_{Q_1\cdot\cdots\cdot Q_m}
=
\prod_{j=1}^{m}F_{Q_j},
\]
with the empty product interpreted as $1$.
Consequently, the interpretations of normalized
formulae are ordinary monomials in the functions
associated with prime formulae. This leads us to study
the algebraic independence of those functions. To apply some of the known results that follow, we consider the extension of functional interpretations to germs of complex functions at a specific point.

\medskip

More precisely, by structural induction, every $F_A$ is positive and
real analytic on $(0,\infty)^n$ (see Remark \ref{rmk domain of functions} for our convention on $n$ and domains). Moreover $F_A(\mathbf 1)=1$, where
$\mathbf 1=(1,\ldots,1)$, because the coordinate functions and the constant
function $1$ have this value, and
\[
1\cdot1=1,
\qquad
\E(1,1)=1.
\]
Each $F_A$ therefore admits a holomorphic extension
to a complex neighborhood of $\mathbf 1$ and we write $F_A$ for the resulting complex analytic
germ, too.

\subsection{Independence results for complex analytic germs}
The following two results hold for complex analytic germs, more general than functional interpretations of formulae in $\mathbf{S}$.

\begin{lemma}\label{lem:binomial}
Let \(Z_1,\ldots,Z_r\) be algebraically independent over \(\C\), and
let \(M_1,\ldots,M_s\) be distinct nonconstant monomials in them,
with nonnegative integer exponents and coefficient \(1\). If
\[
 \prod_{j=1}^s(1+M_j)^{q_j}=c,\qquad
 q_j\in\mathbb Z,\quad c\in\C,\quad c\neq 0,
\]
then \(q_1=\cdots=q_s=0\).

\end{lemma}
\begin{proof}
Due to algebraic independence we can treat the \(Z_i\) as
indeterminates. Let us write \(M_j=\prod_{i=1}^r Z_i^{\alpha_{ji}}\) and 
choose an integer \(R\ge2\) larger than every exponent \(\alpha_{ji}\).
We next substitute \(Z_i=t^{R^{i-1}}\)
in the resulting identity, which gives us
\[
 \prod_{j=1}^s(1+t^{d_j})^{q_j}=c,\qquad
 d_j=\sum_{i=1}^r\alpha_{ji}R^{i-1}.
\]
The \(d_j\) are positive and distinct, by uniqueness of base-\(R\)
representations.
If some \(q_j\ne0\), we choose the largest \(d=d_j\) among those
with nonzero exponent. Let \(\zeta\) be a primitive \(2d\)-th
root of unity. Then \(\zeta^d=-1\), whereas
\(1+\zeta^{d_i}\ne0\) whenever \(0<d_i<d\).
The zero of \(1+t^d\) at \(\zeta\) is simple, since
\(d\zeta^{d-1}\ne0\). Hence the displayed rational function has
a zero or pole there, with nonzero order \(q_j\), which is
impossible for a nonzero constant.
\end{proof}

The following result is the functional transcendence theorem of Ax \cite{Ax} (or Ax-Schanuel theorem),
applied to germs (equivalently, to their formal Taylor series).
Here transcendence degree means the maximum cardinality of an
algebraically independent subset of a field extension.
In particular, a field generated by \(d\) elements has transcendence
degree \(d\) if and only if those generators are algebraically independent.

\begin{theorem}\label{thm:ax}
Let \(f_1,\ldots,f_m\) be complex analytic germs in \(n\) variables,
linearly independent over \(\Q\) modulo constants, i.e.
\[
 \sum_{i=1}^m q_i f_i\in\C,\quad q_i\in\Q
 \quad\Longrightarrow\quad q_1=\cdots=q_m=0.
\]
Then
\[
 \trdeg_{\C}\C(f_1,\ldots,f_m,\exp f_1,\ldots,\exp f_m)
 \ge m+\rk\left(\frac{\partial f_i}{\partial X_j}\right),
\]
where the matrix rank is over the fraction field of analytic germs.
\end{theorem}

\subsection{Algebraic independence of normalized prime formulae}

The following proposition is one of the two main ingredients
in the proof of Theorem~\ref{thm:main}.

\begin{proposition}\label{prop:independence}
Let $p_1,\ldots,p_n$ be distinct propositional letters,
with $n\geq1$, and let $A^{(1)},\dots,A^{(m)}$ be prime formulae
whose letters belong to this list. Suppose that these
formulae are pairwise distinct modulo $\equiv$.
Then their functional interpretations $F_{A^{(1)}},\ldots,F_{A^{(m)}}$ are algebraically independent over $\C$, regarded as
complex analytic germs at
$\mathbf{1}=(1,\ldots,1)\in\C^n$.
\end{proposition}

\begin{proof}
Let $A^*$ be the set containing one representative from each class of prime formulae and propositional letters that appear in construction of formulae $A^{(1)},\dots,A^{(m)}$ (set $A^*$ can be constructed recursively. Each $A^{(i)}$ is either a variable or of the form $\E(B_i, C_i)$, where $B_i$, $C_i$ are normalized. Then, we add to $A^*$ the prime factors of $B_i$ and $C_i$ and apply the same procedure on them. As prime factors of $B_i$ and $C_i$ have smaller number of ``$\E$'' operations than $A^{(i)}$, the procedure ends in finitely many steps.)

Next, we arrange elements of $A^*$ in a sequence, say $A_1,\dots,A_l$ such that for every $A_i$ which is of the form $\E(B_i,C_i)$, the prime factors of $B_i$ and $C_i$ are among $A_1,\dots,A_{i-1}$. Such a sequence may not be unique in general, but for our purposes any will serve. We also assume that first $n$ prime formulae of the sequence are letters $p_1,\dots,p_n$. Our goal is to inductively show that the functions $F_{A_1},\dots,F_{A_i}$ are algebraically independent over $\mathbb C$. 

As Theorem \ref{thm:ax} asserts algebraic independence of functions and their exponentials, we will not be working with the functions $F_{A_i}$ directly, but with their (modified) logarithms. 

We construct a sequence of sets $\mathcal B_i$ with $\mathcal B_n=\{p_1,\dots,p_n\}$ and given $\mathcal B_{i-1}$, and $A_i=\E(B_i,C_i)$,
\[
\mathcal B_i=\begin{cases}
    \mathcal B_{i-1},\quad \text{if } B_i \text{ is } I , \text{ or } B_i\in\mathcal B_{i-1}\\
    \mathcal B_{i-1}\cup \{B_i\}.
\end{cases}
\]
The sets $\mathcal B_i$ are collecting all the ``basis'' functions that are used in the construction of the following sets of logarithms. For a normalized formula $B$ we write $L_B$ to denote $\log(1+F_{B})$ where $\log$ is the holomorphic branch of the logarithm near 2 and whose value at 2 is $\log2$. We define
\begin{align*}
\mathcal H_i&:=\{H_{A_j}:=F_{C_j}L_{B_j}\mid A_j=\E(B_j,C_j),\,j=n+1,\dots,i\},\\
\mathcal L_i&:=\{L_B\mid B\in \mathcal B_i\}\cup \mathcal H_i.
\end{align*}

Here, in definition of $\mathcal H_i$, we are only concerned with elements $A_i$ that start with index $n+1$, as they have  (normalized) representation $\E(B_i,C_i)$, unlike the letters $p_1,\dots,p_n$.
 
In this way, we obtain a sequence of logarithmic generators. If we let $e^\mathcal L$ to denote the set $\{e^F\mid F\in \mathcal L\}$, we have the following claim.\\

\noindent\emph{Claim 1.} The field $K_i:=\mathbb C(\mathcal L_i,e^{\mathcal L_i})$ is generated with elements $(L_B)_{B\in \mathcal B_i}$, $x_1,\dots,x_n$, $F_{A_{n+1}},\dots,F_{A_i}$. In other words,

\begin{equation}\label{eq field equality}
K_i=\mathbb C\left((L_B)_{B\in \mathcal B_i}, x_1,\dots,x_n,F_{A_{n+1}},\dots,F_{A_i}\right).
\end{equation}

\begin{proof}[Proof of Claim 1.]
This is because $e^{H_{A_i}}=(1+F_{B_i})^{F_{C_i}}=F_{A_i}+1$, and by construction, $L_B=\log(1+F_{B})$, for some $B\in\mathcal B_i$ so that $F_{B}=e^{L_B}-1$ is a monomial in $F_{A_1},\dots,F_{A_i}$. Finally, we note that each $H_{A_i}$ is already in $\mathbb C(\mathcal L_i)$.
\end{proof}

Our goal is to prove\\

\noindent\emph{Claim 2.} The field $K_i$ in \eqref{eq field equality} has transcendence degree precisely $|\mathcal B_i|+i$.\\

Then, Proposition \ref{prop:independence} follows from Claim 2, as $(L_B)_{B\in \mathcal B_i}$, $x_1,\dots,x_n$ and functions $F_{A_{n+1}},\dots,F_{A_i}$ are generators of $K_i$ and there are $|\mathcal B_i|+i$ of them, so they must be algebraically independent. 

We prove the Claim 2 by induction on $i$ with the case $i=n$ as the basis. \\

\noindent\emph{Claim 3.} $\trdeg K_n=2n$.

\begin{proof}[Proof of Claim 3.]
    We use Ax's theorem applied to the logarithms $\log(1+x_1),\dots,\log(1+x_n)$. By Lemma \ref{lem:binomial}, they are linearly independent over $\mathbb Q$ modulo constants. Further, their Jacobian (with respect to variables $x_1,\dots,x_n$) is diagonal, with non-zero diagonal entries $\frac{1}{1+x_i}$, hence of full rank $n$. The claim follows from Theorem \ref{thm:ax}.
\end{proof}

\begin{proof}[Proof of Claim 2.]

Suppose that the claim is true for $\mathcal L_{i-1}$. By construction $\mathcal B_i=\mathcal B_{i-1}$ or $\mathcal B_i = \mathcal B_{i-1}\cup \{B_i\}$, where $A_i=\E(B_i,C_i)$. Suppose that we are in this latter situation and consider a $\mathbb Q$-linear combination of the elements of $\mathcal L'_i:=\mathcal L_{i-1}\cup \{L_{B_i}\}$
\begin{equation}\label{eq linear in proof}
\sum_{B\in\mathcal B_i} q_BL_B+\sum_{j=n+1}^{i-1}q_jH_{{A_j}} = c.
\end{equation}
By clearing denominators if necessary, we may assume that all $q_B$'s and $q_j$'s are integers. Exponentiating \eqref{eq linear in proof}, we obtain
\begin{equation}\label{eq exponential in proof}
e^c=\prod_{B\in\mathcal B_i}\left(1+F_{B}\right)^{q_B}\,\prod_{j=n+1}^{i-1}\left(1+F_{A_j}\right)^{q_j}.
\end{equation}

By construction, all the functions $F_{B}$, $B\in \mathcal B_i$ and $F_{A_j}$, $j=n+1,\dots,i-1$ are pairwise distinct so we can apply Lemma \ref{lem:binomial} and conclude that all the functions in $\mathcal L_i'$ are linearly independent over $\mathbb Q$ modulo constants in $\mathbb C$. Therefore, 
\[
\trdeg\mathbb C\left(\mathcal L_i',e^{\mathcal L_i'}\right)\geq |\mathcal L_i'|+\rk J(\mathcal L_i'),
\]
where $J(\mathcal L_i')$ is the Jacobian of the functions in $\mathcal L_i'$ with respect to variables $x_1,\dots, x_n$. But this is $n$, as $\log(1+x_1),\dots,\log(1+x_n)$ are among the functions in $\mathcal L_i'$. Ax's theorem gives $\trdeg\mathbb C\left(\mathcal L_i',e^{\mathcal L'_i}\right)\geq |\mathcal L_i'|+n=|\mathcal B_i|+i-1$. Similarly as in the proof of  Claim 1, the latter field has $|\mathcal B_i|+i-1$ generators $(L_B)_{B\in\mathcal B_i}$, $x_1,\dots,x_n$, $F_{A_{n+1}},\dots,F_{A_{i-1}}$, so $\trdeg\mathbb C\left(\mathcal L_i',e^{\mathcal L_i'}\right)= |\mathcal B_i|+i-1$. 

If $\mathcal B_i=\mathcal B_{i-1}$, the previous case is vacuous. We next study what happens when enlarging $\mathcal L'_i$ or $\mathcal L_{i-1}$ to $\mathcal L_i$ by adding element $H_{A_i}=F_{C_i}L_{B_i}$. We note that $F_{C_i}$ is already in $\mathbb C\left(\mathcal L_i',e^{\mathcal L'_i}\right)$. This implies that any non-trivial linear equation (over $\mathbb Q$ or even $\mathbb C$) of the form
\begin{equation}
\sum_{B\in \mathcal B_i}q_BL_B+\sum_{j=n+1}^iq_jH_{A_j}=c,
\end{equation}
would imply that the generators $(L_B)_{B\in\mathcal B_i}$, $x_1,\dots,x_n$, $F_{A_{n+1}},\dots,F_{A_{i-1}}$ are algebraically dependent, which contradicts our assumption from the previous step. Therefore, we can apply Ax's theorem once again to obtain 
\begin{equation}\label{eq proof inequality 2}
\trdeg K_i\geq |\mathcal L_i|+\rk J(\mathcal L_i)=|\mathcal B_i|+i. 
\end{equation}
As the elements $(L_B)_{B\in\mathcal B_i}$, $x_1,\dots,x_n$, $F_{A_{n+1}},\dots,F_{A_{i}}$ generate $K_i$ and there are precisely $\mathcal |B_i|+i$ of them, inequality in \eqref{eq proof inequality 2} is an equality.
\end{proof}
This finishes the proof of Proposition \ref{prop:independence}.
\end{proof}

\begin{lemma}\label{lem:separation}
Let $A$ and $B$ be normalized formulae. If
$A\not\equiv B$, then their functional
interpretations are distinct as complex analytic
germs at $\mathbf{1}$, with respect to any common
ambient list of propositional letters.
\end{lemma}

\begin{proof}
First, we note that every prime formula contains a propositional
letter as follows by induction on its
construction. Thus, if
$A\not\equiv B$, at least one propositional
letter occurs in $A$ or $B$.

Let us choose a common ambient list $p_1,\ldots,p_n$ containing
all the letters occurring in $A$ and $B$, and let
$Q_1,\ldots,Q_r$ represent the distinct
$\equiv$-classes of prime factors occurring
in their normalized products. Write $\alpha_j$
and $\beta_j$ for the multiplicities of $Q_j$ in
$A$ and $B$, respectively, so that
\[
F_A=\prod_{j=1}^{r}F_{Q_j}^{\alpha_j},
\qquad
F_B=\prod_{j=1}^{r}F_{Q_j}^{\beta_j}.
\]
Since $A\not\equiv B$, the vectors
$(\alpha_1,\ldots,\alpha_r)$ and
$(\beta_1,\ldots,\beta_r)$ are distinct. Hence
\[
R(Z_1,\ldots,Z_r)
:=
\prod_{j=1}^{r}Z_j^{\alpha_j}
-
\prod_{j=1}^{r}Z_j^{\beta_j}
\]
is a nonzero polynomial.

By Proposition~\ref{prop:independence}, the germs
$F_{Q_1},\ldots,F_{Q_r}$ are algebraically independent
over $\mathbb C$. Therefore
\[
F_A-F_B
=
R(F_{Q_1},\ldots,F_{Q_r})
\neq0
\]
as a germ at $\mathbf{1}$.
\end{proof}

\subsection{From integer identities to analytic identities}

We next show that an identity between functional
interpretations which holds on all positive integer
tuples also holds throughout the positive real domain.
For this, we use the following Wilkie's o-minimality theorem (see \cite{W96} and \cite{W98}).

\begin{theorem}\label{thm:wilkie}
The real exponential field
\[
\R_{\exp}:=(\R,+,\cdot,<,0,1,\exp)
\]
is o-minimal. That is, every subset of $\R$ definable
in $\R_{\exp}$, allowing real parameters, is a finite
union of points and intervals.
\end{theorem}

\begin{lemma}\label{lem:integer}
Let $A$ and $B$ be formulae, and consider their
functional interpretations on a common domain
$(0,\infty)^n$, with $n\geq1$. If $F_A$ and $F_B$
agree on $\mathbb{N}^n$, then they agree throughout
$(0,\infty)^n$.
\end{lemma}

\begin{proof}
Each functional interpretation is positive and real
analytic on $(0,\infty)^n$, as follows by structural
induction using multiplication and
\[
\E(a,b)=\exp\bigl(b\log(1+a)\bigr)-1>0,
\qquad a,b>0.
\]
The same induction shows that each interpretation
is definable in $\R_{\exp}$. Indeed, the logarithm
on the positive reals is definable by the equation
$\exp y=x$, and compositions and arithmetic operations
preserve definability.

Let us put $f:=F_A-F_B$. We prove by induction on $k$ that
\[
f=0
\quad\text{on}\quad
(0,\infty)^k\times \N^{n-k},
\qquad 0\leq k\leq n.
\]
The case $k=0$ is our assumption. Suppose that the
statement holds for some $k<n$, and let us prove
it for $k+1$.

We fix arbitrary positive real numbers $x_1,\ldots,x_k$
and positive integers $m_{k+2},\ldots,m_n$, and
consider the function
\[
g(t):=
f(x_1,\ldots,x_k,t,m_{k+2},\ldots,m_n),
\qquad t>0.
\]
This function is real analytic and definable in
$\R_{\exp}$, with the fixed coordinates as parameters.
By the induction hypothesis,
\[
g(m)=0
\qquad\text{for every }m\in\N.
\]
Thus its zero set is infinite. By
Theorem~\ref{thm:wilkie}, this zero set is a finite
union of points and intervals, so it must contain
a nonempty open interval. By the identity theorem for real analytic functions, it follows that $g(t)=0$ for every $t>0$.

Since the fixed coordinates were arbitrary, we obtain
\[
f=0
\quad\text{on}\quad
(0,\infty)^{k+1}\times(\N)^{n-k-1}.
\]
This completes the induction step. Taking $k=n$
gives $F_A=F_B$ throughout $(0,\infty)^n$.
\end{proof}

\subsection{Proof of Theorem~\ref{thm:main}}

\begin{proof}
Let $A$ and $B$ be formulae such that
\[
v(A)=v(B)
\]
under every valuation $v\colon\mathcal P \to\N$
in $\mathcal N$. We must show that
$\mathbf S\vdash A= B$.

If neither formula contains a propositional letter,
the normalization procedure reduces both formulae
to $ I $, and the conclusion follows.
We may therefore assume that the letters occurring
in $A$ and $B$ form a nonempty finite list
$p_1,\ldots,p_n$.

Consider the functional interpretations $F_A$ and $F_B$
on the common domain $(0,\infty)^n$. Our assumption
means precisely that these functions agree on
$\N^n$. By Lemma~\ref{lem:integer}, they therefore
agree throughout $(0,\infty)^n$.

By Lemma~\ref{lem:normalization}, choose normalized
formulae $A_0$ and $B_0$ such that
\[
\mathbf S\vdash A= A_0,
\qquad
\mathbf S\vdash B= B_0.
\]
The normalization procedure introduces no additional
propositional letters, so their functional
interpretations have the same ambient domain.
By Lemma~\ref{lem:functional-soundness}, the two
normalization derivations give
\[
F_{A_0}=F_A=F_B=F_{B_0}
\qquad\text{on }(0,\infty)^n.
\]

It follows that $F_{A_0}$ and $F_{B_0}$ also agree
as complex analytic germs at
$\mathbf{1}=(1,\ldots,1)$.
Indeed, their difference vanishes on a real
neighborhood of $\mathbf{1}$, so all its real
partial derivatives vanish there. These derivatives
determine the Taylor coefficients of its holomorphic
extension at $\mathbf{1}$, and hence that extension
is zero in a complex neighborhood of $\mathbf{1}$.

Lemma~\ref{lem:separation} now implies
\[
A_0\equiv B_0.
\]
Since $\equiv$ is generated by the
commutative-monoid axioms, we obtain
\[
\mathbf S\vdash A_0= B_0.
\]
Combining this with the two normalization derivations,
symmetry and transitivity yield
\[
\mathbf S\vdash A= B,
\]
as required.
\end{proof}

\subsection{Isomorphic objects in free relevant categories}\label{sec main cor}

As observed by Do\v{s}en and Petri\'c in \cite[Section~3.2]{DP07}, the arithmetic completeness of $\mathbf S$ allows us to characterize isomorphic objects in free relevant categories. To see how this comes about, we briefly recall some of the relevant notions and constructions.

A \emph{relevant category} is a symmetric monoidal closed category equipped with a diagonal natural transformation $X\to X\otimes X$ satisfying certain coherence conditions \cite{P02,DP07}. We note that in the categorical interpretation, $A\cdot B$ denotes $A\otimes B$, and $\E(A,B)$ denotes the internal $\text{Hom}(B,A)$. Of particular interest to us is the category $\mathbf{FinSet}_*$ of finite pointed sets and basepoint-preserving maps, which, equipped with the smash product $\otimes$ and pointed internal $\text{Hom}$, is a relevant category
(see \cite[Section~3.1]{DP07} for details).

For a finite pointed set $X$, let $d(X)=|X|-1$ denote its \emph{reduced cardinality}, that is, the number of its non-basepoint elements. Denoting by $I$ the monoidal unit, we have

\[
d(I)=1,\qquad d(X\otimes Y)=d(X)\cdot d(Y),
\]
and
\[
d(\text{Hom}(X,Y))=(1+d(Y))^{d(X)}-1 =\E\bigl(d(Y),d(X)\bigr).
\]

In particular, every valuation in $\mathcal N$ can be realized by assigning finite pointed sets to propositional letters and taking the reduced cardinalities of the resulting interpretations.

We can now deduce the following consequence of Theorem~\ref{thm:main}.

\begin{corollary}\label{main cor}
Let $\mathcal R$ be a relevant category freely generated by a set of propositional letters. For any two objects $A$ and $B$ of $\mathcal R$, we have
\[
\mathbf S\vdash A=B \quad\Longleftrightarrow\quad A\text{ and }B\text{ are isomorphic in }\mathcal R.
\]
\end{corollary}

\begin{proof}
Suppose first that $\mathbf S\vdash A=B$. Since the axioms of $\mathbf S$ correspond to
canonical isomorphisms in every symmetric monoidal closed category and the inference rules preserve isomorphism, it follows that $A$ and $B$ are isomorphic in $\mathcal R$.

Conversely, suppose that $A$ and $B$ are isomorphic in $\mathcal R$, and let $v$ be an arbitrary valuation in $\mathcal N$. To each propositional letter $p$ we assign a finite pointed set having $v(p)+1$ elements. By the universal property of $\mathcal R$, this assignment extends to a structure-preserving functor
\[
F\colon\mathcal R\longrightarrow\mathbf{FinSet}_*.
\]
In view of the above identities, we have $d(F(C))=v(C)$ for every formula $C$. Since
functors preserve isomorphisms, we obtain
\[
v(A)=d(F(A))=d(F(B))=v(B).
\]
As $v$ was arbitrary, it follows that $\mathcal N\models A=B$, and hence, by Theorem~\ref{thm:main}, that $\mathbf S\vdash A=B$.
\end{proof}
\begin{rmk}
If we compare this result with the characterization of Soloviev \cite{S93}, we see that adjoining a coherent diagonal natural transformation to the free symmetric monoidal closed category does not change the isomorphism classes of its objects.
\end{rmk}

\section{Some examples of arithmetical models of \texorpdfstring{$\mathbf{S}$}{S}}
\label{Section:OtherModels}

Recall that two models $\mathcal{M}_1$ and $\mathcal{M}_2$ (of the same signature) are \emph{isomorphic} if there exists a bijection of the underlying sets $f \colon M_1 \to M_2$ that preserves all functions, relations, and distinguished elements.

\subsection{Examples of incomplete arithmetical models}
\label{sec examples one}
We present five models of $\mathbf S$ over $\mathbb N$ in Table~\ref{tab:models}. Perhaps, the most immediate arithmetic interpretation is given by $\mathcal{M}_1$, in which the connectives $\cdot$ and $\E$ are interpreted as ordinary multiplication and exponentiation, respectively. The rest of the examples illustrate the variety of interpretations compatible with the axioms of $\mathbf{S}$. In all five models, the constant $ I $ is interpreted as $1$, while the connectives $\cdot$ and $\E$ are interpreted as specified in the table.

\begin{table}[!ht]
\centering
\begin{tabular}{|c|c|c|}
\hline
Model & $a\cdot b$ & $\E(a, b)$ \\
\hline\hline
$\mathcal{M}_1$ & $ab$ & $a^b$ \\
\hline
$\mathcal{M}_2$ & $ab$ & $a$ \\
\hline
$\mathcal{M}_3$ & $a+b-1$ & $a+b-1$ \\
\hline
$\mathcal{M}_4$ & $a+b-1$ & $a\cdot 2^{b-1}$ \\
\hline
$\mathcal{M}_5$ & $\max(a,b)$ & $\max(a,b)$ \\
\hline
\end{tabular}
\caption{Five models of $\mathbf{S}$}
\label{tab:models}
\end{table}

It is straightforward to verify that the axioms of $\mathbf{S}$ are satisfied in each of the models. Moreover, the models are pairwise non-isomorphic, and none of them is isomorphic to $\mathcal{N}$, as can be directly checked. For instance, $\mathcal{M}_2$ and $\mathcal{M}_4$ are not isomorphic, since $\E(x,y)= x$ holds in $\mathcal{M}_2$ but fails in $\mathcal{M}_4$.

Table~\ref{tab:completeness} presents, for each model, an equation that holds in the corresponding model but is not provable in $\mathbf{S}$, hence $\mathbf S$ is not complete with respect to any of the models. 

\begin{table}[ht]
\centering
\small
\begin{tabular}{|c|c|c|c|}
\hline
Model & Equation & Interpretation & Interpretation in $\mathcal N$ \\
\hline\hline
$\mathcal{M}_1$ & $\E( I ,x)= I $
& $1^x=1$ & $2^x-1=1$ \\
\hline
$\mathcal{M}_2$ & $\E(x,y)=x$ & $x=x$ & $(1+x)^y-1=x$ \\
\hline
$\mathcal{M}_3$ & $x\cdot y= \E(x,y)$ & $x+y-1=x+y-1$ & $xy=(1+x)^y-1$ \\
\hline
$\mathcal{M}_4$ & \makecell{$\E(x, y)\cdot \E(x,y)$ \\ $= \E(x\cdot x,y)\cdot \E( I ,y)$}
& $x\cdot 2^y-1=x\cdot 2^y-1$ & \makecell{$((1+x)^y-1)^2$\\
$=((1+x^2)^y-1)(2^y-1)$} \\ 
\hline
$\mathcal{M}_5$ & $x\cdot x= x$ & $\max(x,x)=x$ & $x^2=x$ \\
\hline
\end{tabular}
\caption{Equations valid in the corresponding models but not provable in $\mathbf{S}$}
\label{tab:completeness}
\end{table}

For $i=1,\dots, 5$, equation $A_i=B_i$ from the Equation column corresponding to the model $\mathcal M_i$ is immediate in $\mathcal M_i$, while its failure in $\mathcal{N}$ is readily verified by a suitable choice of the variables. Since $\mathcal{N}\vDash\mathbf{S}$, soundness gives $\mathbf{S}\not\vdash A_i= B_i$.

\subsection{Examples of complete arithmetical models}

Let $r>1$ be an integer and let $C_r:=\{1,\dots,r\}$. We equip $C_r$ with operations $\cdot_r$ and $\E_r$ as $a\cdot_r b=\E_r(a, b)=\max(a,b)$. It is not difficult to see that $\mathcal{C}_r:=\left(C_r,\cdot_r,\E_r,1\right)$ is a model of $\mathbf{S}$, however, $\mathbf{S}$ is not complete with respect to $\mathcal{C}_r$, as for example we have $x\cdot_r x=x$, for every $x\in C_r$ (see model $\mathcal M_5$ in Section \ref{sec examples one}). 

We further construct the product model $\mathcal{D}_r=\mathcal N\times\mathcal C_r$ and equip it with coordinate-wise interpretations of $\cdot$ and $\E$, i.e.
\begin{align*}
    (a,i)\cdot (b,j)&= \big(a\cdot b,\max(i,j)\big),\\
    \E((a,i),(b,j))&=\big((a+1)^b-1,\max(i,j)\big),
\end{align*}
and distinguished constant $(1,1)$. Then, $\mathcal D_r$ is still a model of $\mathbf S$, and this time $\mathbf S$ is complete with respect to $\mathcal D_r$. Indeed, the map $a\mapsto (a,1)$ identifies $\mathcal N$ as a subalgebra of $\mathcal D_r$ and we have
\[
\mathcal D_r \vDash A=B \implies \mathcal N \vDash A=B\implies \mathbf S \vdash A=B.
\]
However, for different positive integers $r\neq s$, $\mathcal D_r$ is not isomorphic to $\mathcal D_s$ as $\mathcal D_r$ has $r$ multiplicative idempotents $(1,1),\dots,(1,r)$, while $\mathcal D_s$ has $s$. 

We can put the model structure of $\mathcal D_r$ on $\mathbb N$ directly, by using bijection $f_r(a,i):=r(a-1)+i$. Taking $n=f_r(a,i),\,m=f_r(b,j)\in \mathbb N$, the inherited model structure on $\mathbb N$ then becomes:
\begin{align*}
    n\cdot m &= r(ab-1)+\max(i,j)\\
    \E(n, m) &=r\big((a+1)^b-2\big)+\max(i,j),
\end{align*}
with distinguished unit $1$. In this way we obtain a family of models on $\mathbb N$ which are pairwise non-isomorphic and for which $\mathbf S$ is complete.

\end{document}